\documentclass[a4paper,11pt,reqno]{amsart}
\usepackage[T1]{fontenc}
\usepackage{lmodern}
\usepackage{microtype}
\usepackage{amssymb,amsmath,amsthm,enumitem}
\usepackage[british]{babel}
\usepackage{indentfirst}
\usepackage[margin=22mm]{geometry}
\usepackage[square,sort,comma,numbers]{natbib}
\usepackage{tikz,float}
\usetikzlibrary{arrows.meta}
\usepackage{hyperref}
\hypersetup{colorlinks=true,linkcolor=black,urlcolor=black,citecolor=black,
	pdftitle={Arc-disjoint in- and out-branchings with prescribed roots},
	pdfauthor={J\o rgen Bang-Jensen, Yumeng Jian, Yuxuan Lu, Yun Wang}}
\newtheorem{theorem}{Theorem}[section]
\newtheorem{lemma}[theorem]{Lemma}
\newtheorem*{claim}{Claim}
\newtheorem{proposition}[theorem]{Proposition}
\newtheorem{corollary}[theorem]{Corollary}
\newtheorem{conj}{Conjecture}[section]
\newtheorem{conjecture}[theorem]{Conjecture}
\newtheorem{problem}{Problem}
\theoremstyle{definition}

\title[]{Arc-disjoint in- and out-branchings with prescribed roots}
\author{J{\o}rgen Bang-Jensen}
\thanks{JBJ: Department of Mathematics and Computer Science,
University of Southern Denmark, Odense DK-5230, Denmark.
\texttt{jbj@imada.sdu.dk}}

\author{Yumeng Jian}
\thanks{YMJ: School of Mathematics and Statistics, Ningxia University,
Yinchuan 750021, China. \texttt{jianyumeng0510@163.com}}

\author{Yuxuan Lu}
\thanks{YXL: Mathematical Research Center, Shandong University,
Jinan 250100, China. \texttt{yuxuanlu\_sdu@mail.sdu.edu.cn}}

\author{Yun Wang}
\thanks{YW: Data Science Institute, Shandong University,
Jinan 250100, China. Supported by the National Natural Science
Foundation of China (No.~12501489) and the China Postdoctoral
Science Foundation (Nos.~2025M773101 and 2026T190825).
\texttt{yunwang@sdu.edu.cn}}

\date{}
\begin{document}
\begin{abstract}
We prove that for all positive integers $p,q$, every
$(p+q+\max\{p,q\})$-arc-strong digraph contains $p$
out-branchings and $q$ in-branchings with prescribed roots, all
pairwise arc-disjoint. The case $p=q=1$ settles a conjecture of
Thomassen, and the bound three is best possible.
In a $3$-arc-strong digraph with $n$ vertices and $m$ arcs, we can find
the two branchings with prescribed roots in $O(n^3(n+m))$ time.
For each such pair $p,q$, we construct
a $(p+q)$-regular $(p+q)$-arc-strong digraph with no such branchings
for any choice of the roots. As a corollary, every $3k$-arc-strong
digraph contains $k$ pairwise arc-disjoint
strong spanning subdigraphs.
The case $k=2$ settles a conjecture of Bang-Jensen and Yeo.
\end{abstract}
\maketitle

\section{Introduction}

Throughout, graphs and digraphs are simple. Multigraphs may have parallel
edges and directed multigraphs may have parallel arcs, but neither may have loops.
Nash-Williams and Tutte independently characterized multigraphs with $k$
edge-disjoint spanning trees.

\begin{theorem}[Nash-Williams~\cite{NW61}, Tutte~\cite{Tutte}]\label{trees}
A multigraph $G$ has $k$ edge-disjoint spanning trees if and only if
every partition $\mathcal F$ of $V(G)$ into sets
$V_1,\ldots,V_t$ with $V_i\ne\varnothing$ for all $i$ has the property that the number $e_{\mathcal F}$
of edges joining different sets of the partition satisfies
$e_{\mathcal F}\ge k(t-1)$.
\end{theorem}

It follows from this characterization that every $2k$-edge-connected
multigraph has $k$ edge-disjoint spanning trees. For $k\ge2$,
the edge-connectivity bound is best possible. Kaiser~\cite{Kaiser} gave a short
constructive proof of Theorem~\ref{trees}. It follows from that proof
and also from matroid techniques that one can check the existence of
$k$ edge-disjoint spanning trees in polynomial time and construct
such a collection whenever one exists.

For digraphs there are several natural analogues of (spanning) trees.
An \textbf{out-tree} is an oriented tree containing one vertex of
in-degree zero, called the root, such that all other vertices have
in-degree one. Reversing all arcs of an out-tree yields an
\textbf{in-tree} with the same root. An \textbf{out-branching}
(\textbf{in-branching}) of a digraph $D$ is a spanning out-tree
(in-tree) of $D$. A digraph $D$ is \textbf{strong} if for every pair
of distinct vertices $x,y\in V(D)$, $D$ contains an $(x,y)$-path.
For a positive integer $k$, $D$ is \textbf{$k$-arc-strong} if $D-F$
is strong for every $F\subseteq A(D)$ with $|F|<k$.

Edmonds characterized the directed multigraphs containing $k$
arc-disjoint out-branchings (in-branchings) with prescribed roots.
We formulate the case of identical roots, from which the more
general statement easily follows.

\begin{theorem}[Edmonds~\cite{Edmonds}]\label{edmonds}
A directed multigraph $D$ has $k$ arc-disjoint out-branchings
(in-branchings) rooted at $u\in V(D)$ if and only if the in-degree
(out-degree) of every $\varnothing\ne X\subseteq V(D)\setminus\{u\}$ is at least $k$.
\end{theorem}

By Menger's theorem (see~\cite{BG}), the
condition for out-branchings is equivalent
to the existence of $k$ arc-disjoint paths from $u$ to each other
vertex, and the condition for in-branchings to the existence of $k$
arc-disjoint paths from each other vertex to $u$. Thus one can check
in polynomial time whether a directed multigraph has such branchings.
Furthermore, Lov\'asz~\cite{Lovasz}
gave a constructive proof of Theorem~\ref{edmonds} from which it follows
that one can also construct $k$ arc-disjoint out-branchings
(in-branchings) rooted at $u$ in polynomial time whenever they exist.

A very natural problem (with several practical applications) is to ask
for an in-branching and an out-branching, both rooted at the same
vertex $s$ or at different vertices $r,s$, with the property that
these share no arc. Contrary to the case of edge-disjoint spanning
trees, this problem is very difficult. Thomassen proved that the
problem of deciding whether an arc-disjoint out-branching and
in-branching with a prescribed common root exist is NP-complete
(see~\cite{BJ}). He also made the following conjecture, which has
attracted a lot of attention during the more than 35 years since
it was formulated. Here,  $B_u^+$ ($B_u^-$) denotes an out-branching
(in-branching) rooted at $u$.

\begin{conj}[Thomassen~{\cite[Conjecture~18]{Thomassen}}]\label{conj:nonsepbranching}
For every positive integer $k$ there exists an integer $K(k)$
such that, for every $K(k)$-arc-strong digraph $D$ and every
$u\in V(D)$, there exists $B_u^+$ such that $D-A(B_u^+)$ is
$k$-arc-strong.
\end{conj}

Already the existence of $K(1)$ would imply the following.

\begin{conj}[see Bang-Jensen and Wang~\cite{BWS}]\label{conj:thomassen}
There exists a positive integer $K$ such that every
$K$-arc-strong digraph $D$ has arc-disjoint branchings $B_u^+$ and $B_v^-$ for every
$u,v\in V(D)$.
\end{conj}

Conjecture~\ref{conj:thomassen} is known to hold for semicomplete
digraphs~\cite{BW}, locally semicomplete digraphs~\cite{BH} and
semicomplete compositions~\cite{BWC}. For branchings with unspecified
roots in digraphs of independence number at most two, see
Bang-Jensen, Bessy, Havet and Yeo~\cite{BBHY}.

We settle Conjecture~\ref{conj:thomassen}. In fact, we prove the following stronger result.

\begin{theorem}\label{main}
Let $p,q$ be positive integers, let $D$ be a
$(p+q+\max\{p,q\})$-arc-strong digraph and let
$a_1,\ldots,a_p,b_1,\ldots,b_q$ be vertices of $D$, not necessarily
distinct. Then $D$ contains $p$ out-branchings rooted at
$a_1,\ldots,a_p$, respectively, and $q$ in-branchings rooted at
$b_1,\ldots,b_q$, respectively, all pairwise arc-disjoint.
\end{theorem}

Taking $p=q=1$ in Theorem~\ref{main} confirms Conjecture~\ref{conj:thomassen}
with $K=3$. This bound is sharp~\cite{BBHY}.
Given a $3$-arc-strong digraph $D$ and vertices $u,v\in V(D)$, we
can find arc-disjoint branchings $B_u^+$ and $B_v^-$ in
$O(n^3(n+m))$ time, where $n=|V(D)|$ and $m=|A(D)|$.
For all positive integers $p,q$, we prove that there is a $(p+q)$-regular
$(p+q)$-arc-strong digraph in which no choice of roots yields $p$ out-branchings
and $q$ in-branchings, all pairwise arc-disjoint (see Proposition~\ref{lower}).

Another consequence of Theorem~\ref{main} concerns strong arc-decompositions.
A \textbf{strong arc-decomposition} of a digraph
$D$ is a partition of $A(D)$ into two sets $A_1$ and $A_2$ such
that both $(V(D),A_1)$ and $(V(D),A_2)$ are strong. Bang-Jensen and Yeo proposed the following conjecture.

\begin{conj}[Bang-Jensen and Yeo~\cite{BY}]\label{conj:strongarc}
There exists a positive integer $K$ such that every
$K$-arc-strong digraph of order at least two admits a strong
arc-decomposition.
\end{conj}

Strong arc-decompositions have been studied in locally semicomplete
digraphs~\cite{BH}, in split digraphs~\cite{BWS} and in digraphs with
a bounded number of non-neighbours at each vertex~\cite{ZBG}
(see also~\cite{SGA,BGY}).

We deduce the following two corollaries from Theorem~\ref{main}, confirming
Conjectures~\ref{conj:strongarc} and~\ref{conj:nonsepbranching}, respectively.

\begin{corollary}\label{strong}
Let $k$ be a positive integer. Every $3k$-arc-strong digraph $D$ contains $k$ pairwise arc-disjoint strong spanning
subdigraphs, each with $2|V(D)|-2$ arcs. In particular, every
$6$-arc-strong digraph of order at least two has a strong arc-decomposition.
\end{corollary}

\begin{corollary}\label{nonseparating}
Let $k$ be a positive integer and let $D$ be a $(3k+2)$-arc-strong digraph.
For every $u\in V(D)$, there is an out-branching $B_u^+$ such that
$D-A(B_u^+)$ is $k$-arc-strong.
\end{corollary}

\textbf{The rest of the paper is organised as follows.}
Section~\ref{notation} introduces our terminology and notation.
In Section~\ref{packing} we prove Theorem~\ref{main} and derive
Corollaries~\ref{strong} and~\ref{nonseparating}. We also show that
$(p+q)$-arc-connectivity does not suffice in Theorem~\ref{main}.
Section~\ref{subpart} extends Theorem~\ref{main} to directed multigraphs
satisfying a weaker cut condition. In Section~\ref{lowersec} we discuss
the bounds on arc-connectivity and some open problems.

\section{Notation}\label{notation}

Notation and terminology not defined here are consistent with~\cite{BG}.
All digraphs and directed multigraphs are finite and nonempty. The definitions
of branchings, arc-connectivity and strong arc-decompositions apply to both.
In a directed multigraph, we count parallel arcs
separately when computing degrees and cut sizes.
For integers $k\ge0$, put $[k]=\{1,\ldots,k\}$, with $[0]=\varnothing$.

For a digraph or directed multigraph $D$, let $V(D)$ and $A(D)$ denote its vertex set and
arc set, respectively. The \emph{order} of $D$ is $|V(D)|$.
For $X\subseteq V(D)$, let $D\langle X\rangle$ denote the subdigraph
induced by $X$. For $A\subseteq A(D)$, we denote by $D-A$ the spanning
subdigraph obtained from $D$ by deleting the arcs in $A$.  
For $v\in V(D)$, the \emph{in-degree} $d_D^-(v)$ and \emph{out-degree}
$d_D^+(v)$ count the arcs entering and leaving $v$, respectively.
We call $D$ \emph{$d$-regular} if every vertex has
in-degree and out-degree $d$. The \emph{minimum semi-degree} of $D$
is $\delta^0(D) =\min\{\delta^-(D),\delta^+(D)\}$, where $\delta^-(D)$
and $\delta^+(D)$ are the minimum in-degree and minimum out-degree of $D$,
respectively.

For $X\subseteq V(D)$, an arc $uv$ \emph{enters} $X$ if
$u\notin X$ and $v\in X$, and
\emph{leaves} $X$ if $u\in X$ and $v\notin X$. We denote the numbers
of arcs entering and leaving $X$ by $d_D^-(X)$ and $d_D^+(X)$,
respectively. For $X,Y\subseteq V(D)$, let $e_D(X,Y)$ count the arcs
from $X$ to $Y$. For a subdigraph $H$ of $D$
and $X\subseteq V(D)$, let $d_H^-(X)$ and $d_H^+(X)$ denote the numbers
of arcs of $H$ entering and leaving $X$, respectively.

All paths and cycles are directed. An \emph{$(x,y)$-path} is a path
from $x$ to $y$. We allow the trivial $(x,x)$-path consisting of
the single vertex $x$. For a path $P$, we use $P[x,y]$
to denote the subpath of $P$ from $x$ to $y$.
For $X,Y\subseteq V(D)$ with $X\ne\varnothing$ and $Y\ne\varnothing$, an \emph{$(X,Y)$-path} is
an $(x,y)$-path $P$ with $x\in X$ and $y\in Y$ such that
$V(P)\cap(X\cup Y)=\{x,y\}$. For singleton sets, we abbreviate
$(\{x\},Y)$-path and $(X,\{y\})$-path to $(x,Y)$-path and
$(X,y)$-path, respectively.
A set $X$ meets $P$ if $X\cap V(P)\ne\varnothing$. Otherwise $X$
is disjoint from $P$.

An \emph{out-forest rooted at $U$} is a subdigraph of $D$ whose components
are out-trees with set of roots $U$. It is \emph{spanning} if it contains
every vertex of $D$. We can define an \emph{in-forest rooted at $U$} similarly.

\section{Proofs of the main results}\label{packing}

In Section~\ref{subsec:main-results} we derive Theorem~\ref{main} from a
sufficient cut condition for arc-disjoint spanning forests with prescribed
root sets and deduce Corollaries~\ref{strong} and~\ref{nonseparating}.
We then give a lower bound on the required arc-connectivity.
In Section~\ref{subsec:forests} we prove a lemma on deleting a path and
use it to show that the cut condition suffices. We then give an algorithm
for $p=q=1$ and determine its running time.

\subsection{Derivation of the main results}\label{subsec:main-results}

Let $D$ be a directed multigraph and let $p,q$ be positive integers.
Fix root sets $\varnothing\ne O_i\subseteq V(D)$ for $i\in[p]$ and $\varnothing\ne I_j\subseteq V(D)$ for $j\in[q]$.
For $X\subseteq V(D)$, let $a(X)$ count the indices $i\in[p]$ with
$O_i\cap X=\varnothing$ and $b(X)$ the indices $j\in[q]$ with
$I_j\cap X=\varnothing$.

Assign an auxiliary set $W_i^+\subseteq V(D)$ to each $O_i$ and
an auxiliary set $W_j^-\subseteq V(D)$ to each $I_j$.
If $|O_i|=1$, we require only that $|W_i^+|=1$.
Otherwise put $W_i^+=O_i$. Define $W_j^-$ similarly for $I_j$.
Let $c(X)$ count the auxiliary sets disjoint
from $X$, with multiplicity.

\begin{lemma}\label{sets}
Suppose $W_i^+$ and $W_j^-$ can be chosen so that every
$\varnothing\ne X\subseteq V(D)$ satisfies
\begin{equation}\label{forestcuts}
 d_D^-(X)\ge a(X)+c(X),\qquad d_D^+(X)\ge b(X)+c(X).
\end{equation}
Then $D$ contains a spanning out-forest rooted at $O_i$ for each $i\in[p]$
and a spanning in-forest rooted at $I_j$ for each $j\in[q]$,
all pairwise arc-disjoint.
\end{lemma}

We now apply Lemma~\ref{sets} with singleton root sets to prove
Theorem~\ref{main} more generally for directed multigraphs.

\begin{proof}[\bf{Proof of Theorem~\ref{main}}]
Put $O_i=W_i^+=\{a_i\}$ for $i\in[p]$ and $I_j=W_j^-=\{b_j\}$ for
$j\in[q]$. For every $\varnothing\ne X\subsetneq V(D)$, we have
$a(X)\le p$, $b(X)\le q$ and $c(X)\le p+q$. Hence
\[
 \max\{a(X),b(X)\}+c(X)
 \le p+q+\max\{p,q\}
 \le \min\{d_D^-(X),d_D^+(X)\}.
\]
For $X=V(D)$, we have $a(X)=b(X)=c(X)=0$. Thus \eqref{forestcuts}
holds, and Lemma~\ref{sets} gives the required branchings.
\end{proof}

We now use Theorem~\ref{main} to prove Corollaries~\ref{strong} and~\ref{nonseparating}.

\begin{proof}[\bf{Proof of Corollary~\ref{strong}}]
Fix $u\in V(D)$. By Theorem~\ref{main} with $p=q=k$, $D$ has $k$ out-branchings
and $k$ in-branchings, all rooted at $u$ and pairwise arc-disjoint.
Pair each out-branching with a different in-branching. The union of each
pair is strong since the in-branching contains a path from every vertex to $u$
and the out-branching contains a path from $u$ to every vertex.
These $k$ unions are pairwise arc-disjoint spanning subdigraphs, each with
$2|V(D)|-2$ arcs. For $k=2$, adding all unused arcs to either union gives
a strong arc-decomposition.
\end{proof}

\begin{proof}[\bf{Proof of Corollary~\ref{nonseparating}}]
Fix $u\in V(D)$. Apply Theorem~\ref{main} with
$p=k+1$, $q=k$ and all $2k+1$ roots equal to $u$. Delete the arcs of one
out-branching and pair each remaining out-branching with a different
in-branching. As in the proof of Corollary~\ref{strong}, the unions of these
pairs are $k$ arc-disjoint strong spanning subdigraphs, so the remaining
digraph is $k$-arc-strong.
\end{proof}

The branchings in Theorem~\ref{main} require $(p+q)$-arc-connectivity for
arbitrary prescribed roots, since rooting all out-branchings at $u$ and all
in-branchings at $v$ gives $p+q$ arc-disjoint $(u,v)$-paths for any distinct
$u,v\in V(D)$. The next construction shows that $(p+q)$-arc-connectivity
need not suffice even when the roots can be chosen freely.

\begin{proposition}\label{lower}
For every pair of positive integers $p,q$ there is a $(p+q)$-regular
$(p+q)$-arc-strong digraph $D$ in which no choice of roots gives $p$
out-branchings and $q$ in-branchings which are pairwise arc-disjoint.
\end{proposition}

\begin{proof}
Put $d=p+q$. Take vertex-disjoint cycles $C_0,\ldots,C_{d+1}$, where
$C_0$ has length $d(d+1)$ and $C_i$ has length $d$ for $i\in[d+1]$.
Partition $V(C_0)$ into sets $S_1,\ldots,S_{d+1}$ of size $d$.
For each $i\in[d+1]$, pair the arcs of $C_i$ with the vertices of $S_i$
in a one-to-one correspondence. To form $Z_i$, replace each arc $uv$ of
$C_i$ by the path $uxv$, where $x$ is the vertex paired with $uv$.
The cycles $Z_i$ are vertex-disjoint, and each
alternates between $C_i$ and $C_0$.

We now construct $D$. For each vertex $v$ of $C_0,\ldots,C_{d+1}$,
introduce two disjoint sets $L_v$ and $R_v$, each consisting of $d$ new vertices.
Add all arcs from $L_v$ to $R_v$ for each $v$. For each $0\le i\le d+1$
and each arc $uv$ of $C_i$, add all arcs from $R_u$ to $L_v$.
Denote the resulting digraph by $H$. Every vertex of $H$ has in-degree
and out-degree $d$. 
Choose $\ell_v\in L_v$ and $r_v\in R_v$ for each $v$.
For each $i\in[d+1]$ and each arc $vw$ of $Z_i$, delete the arc $\ell_v r_v$
from $H$ and add the arc $\ell_v r_w$. Let $D$ be the resulting digraph.
Around each $Z_i$, every $\ell_v$
loses and gains one outgoing arc, and every $r_v$ loses and gains one
incoming arc. Thus $D$ is $d$-regular. It has $4d^2(d+1)$ vertices
and no loops or parallel arcs. 
Put $A_i=\bigcup_{v\in V(C_i)}(L_v\cup R_v)$ for $0\le i\le d+1$.
The sets $A_0,\ldots,A_{d+1}$ form a partition of $V(D)$.
For $i\in[d+1]$, the only arcs entering or leaving $A_i$ are the arcs
$\ell_u r_v$ with $uv\in A(Z_i)$. Exactly $d$ of them go from $A_0$
to $A_i$ and $d$ go from $A_i$ to $A_0$.

We now show that $D$ is $d$-arc-strong.
Suppose that $d_D^+(S)<d$ for some $\varnothing\ne S\subsetneq V(D)$.
Since $D$ is regular, $d_D^-(S)=d_D^+(S)$. The number of arcs crossing
the cut between $S$ and $V(D)\setminus S$ is therefore
$d_D^-(S)+d_D^+(S)\le 2d-2$.
For $v\in V(C_i)$, let $u$
and $w$ be its predecessor and successor on $C_i$, respectively.
If $L_v$ contains a vertex in $S$ and a vertex outside $S$, each vertex of $R_u$ sends an arc
across the cut to $L_v$, and each vertex of $R_v\setminus\{r_v\}$
receives one from $L_v$. This gives at least $d+(d-1)=2d-1$ arcs across the
cut, contradicting the upper bound of $2d-2$. Hence $L_v$ lies entirely
on one side of the cut. Similarly, counting arcs from $R_v$ to $L_w$ and
from $L_v\setminus\{\ell_v\}$ to $R_v$ shows that $R_v$ also lies entirely
on one side of the cut. 
Since $d^2-1>2d-2$ arcs go from $L_v$ to $R_v$, these two sets lie
on the same side. Let $uv$ be an arc of $C_i$. If $R_u$ and $L_v$ lay
on opposite sides, all $d^2$ arcs from $R_u$ to $L_v$ would cross the cut,
contradicting the upper bound of $2d-2$. Thus $R_u$ and $L_v$ lie on
the same side.
Hence each $A_i$ lies entirely on one side. As $\varnothing\ne S\subsetneq V(D)$, some $A_i$ lies on the opposite side from $A_0$. The $d$ arcs
in each direction between $A_0$ and $A_i$ give $2d$ arcs across the cut,
a contradiction. Thus $D$ is $d$-arc-strong.

Suppose that $D$ contains $p$ out-branchings and $q$ in-branchings, all
pairwise arc-disjoint. Colour the arcs of the out-branchings red and those
of the in-branchings blue. Since the $d+1$ cycles $Z_i$ are vertex-disjoint
and there are at most $d$ distinct roots, we may choose $i$ so that
$L_v\cup R_v$ contains no root for any $v\in V(Z_i)$. Each vertex in
these sets has red in-degree $p$ and blue out-degree $q$. Its red
out-degree is therefore at most $d-q=p$.

Let $uv$ and $vw$ be consecutive arcs of $Z_i$. We show that if
$\ell_v r_w$ is red, then $\ell_u r_v$ is red as well. Each of the $d$
vertices of $R_v$ has red in-degree $p$. If $\ell_u r_v$ were not red,
all $dp$ red arcs entering $R_v$ would come from $L_v$, since $\ell_u r_v$
is the only arc entering $R_v$ from outside $L_v$. Together with the red
arc $\ell_v r_w$, this would give at least $dp+1$ red arcs leaving $L_v$,
contradicting the fact that at most $dp$ red arcs leave $L_v$.
Hence $\ell_u r_v$ is red.

Since $A_i$ contains no root, some red arc $\ell_v r_w$ enters $A_i$.
Apply the preceding argument to $vw$ and then to each preceding arc
in turn around $Z_i$. It follows that $\ell_x r_y$ is red for every
$xy\in A(Z_i)$. By construction, these include all arcs leaving $A_i$.
But in each in-branching, a path from a vertex of $A_i$ to its root
must leave $A_i$ on a blue arc, a contradiction.
\end{proof}

\subsection{Spanning forests with prescribed roots}\label{subsec:forests}

To prove Lemma~\ref{sets}, we first establish three lemmas on paths and cuts.

Let $h$ and $g$ be functions from $\{X:\varnothing\ne X\subseteq V(D)\}$
to $\mathbb Z_{\ge 0}$. We call $h$ \emph{non-increasing} if
$h(X)\ge h(Y)$ whenever $X\subseteq Y$ and \emph{intersecting
supermodular} if $h(X)+h(Y)\le h(X\cap Y)+h(X\cup Y)$ whenever
$X\cap Y\ne\varnothing$. 
The functions $a,b,c$ in Lemma~\ref{sets} have both properties,
since each counts the sets disjoint from $X$ in the corresponding
family, with multiplicity.

Throughout this subsection, $h$ and $g$ are non-increasing and
intersecting supermodular. For each $\varnothing\ne W\subseteq V(D)$, put
$f_W(X)=h(X)+1$ if $X\cap W=\varnothing$ and $f_W(X)=h(X)$ otherwise.
Then $f_W$ is also non-increasing and intersecting supermodular.

We first find a path whose arcs can be deleted while preserving the
required in-degree bound.

\begin{lemma}\label{initial}
Let $D$ be a directed multigraph. Fix a set $U\subseteq V(D)$, a vertex
$y\in U$ and $\varnothing\ne W\subseteq U$. Let $h$ be non-increasing
and intersecting supermodular. Suppose $d_D^-(X)\ge f_W(X)-|X\cap\{y\}|$
for all $\varnothing\ne X\subseteq U$ with $h(X)>0$.
If $D\langle U\rangle$ contains a $(y,W)$-path, then it contains such a
path $P$ with terminal vertex $z$ for which
$d_{D-A(P)}^-(X)\ge h(X)-|X\cap\{z\}|$ for all $\varnothing\ne X\subseteq U$.
\end{lemma}

\begin{proof}
If $y\in W$, the trivial path at $y$ satisfies the conclusion.
We may therefore assume that $y\notin W$.
Start with the out-tree $T$ consisting of $y$ alone.
While $V(T)\cap W=\varnothing$, we extend $T$ by an arc $uv$ of
$D\langle U\rangle$ with $u\in V(T)$ and $v\notin V(T)$.
Throughout the construction we maintain
\begin{equation}\label{treebound}
 d_{D-A(T)}^-(X)\ge f_W(X)-1 \mbox{ for every } \varnothing\ne X\subseteq U.
\end{equation}
We call $\varnothing\ne X\subseteq U$ \emph{tight} if $h(X)>0$ and
equality holds in \eqref{treebound}. At each step we choose $uv$ so that
\eqref{treebound} still holds after the extension and $v$ belongs to every
tight $X$ with $X\cap W\ne\varnothing$.

We first verify \eqref{treebound} for the initial tree. Since $A(T)=\varnothing$,
it suffices to show that $d_D^-(X)\ge f_W(X)-1$. If $h(X)=0$, then
$f_W(X)-1\le 0$. If $h(X)>0$, the hypothesis gives
$d_D^-(X)\ge f_W(X)-|X\cap\{y\}|\ge f_W(X)-1$.
For a tight set $X$, equality forces $y\in X$.

At any stage of the construction, let $X$ and $Y$ be tight sets with
$X\cap Y\ne\varnothing$.
By tightness, submodularity of the in-degree function,
\eqref{treebound} and intersecting supermodularity of $f_W$, we have
\[
\begin{aligned}
 f_W(X)+f_W(Y)-2
 &=d^-_{D-A(T)}(X)+d^-_{D-A(T)}(Y)\\
 &\ge d^-_{D-A(T)}(X\cap Y)+d^-_{D-A(T)}(X\cup Y)\\
 &\ge f_W(X\cap Y)+f_W(X\cup Y)-2\\
 &\ge f_W(X)+f_W(Y)-2 .
\end{aligned}
\]
Hence equality holds throughout. In particular, both $X\cap Y$ and
$X\cup Y$ attain their bounds in \eqref{treebound}. Since
$h(X\cap Y)\ge h(X)>0$, the set $X\cap Y$ is tight.
Suppose $X$ and $Y$ both meet $W$. Then $X\cup Y$ also meets $W$, so
$f_W(X)=h(X)$, $f_W(Y)=h(Y)$ and $f_W(X\cup Y)=h(X\cup Y)$.
If $X\cap Y$ were
disjoint from $W$, we would have $f_W(X\cap Y)=h(X\cap Y)+1$.
Substituting into $f_W(X)+f_W(Y)=f_W(X\cap Y)+f_W(X\cup Y)$, we obtain
$h(X)+h(Y)=h(X\cap Y)+h(X\cup Y)+1$, contrary to the intersecting
supermodularity of $h$. Hence $X\cap Y$ meets $W$.

Suppose $T$ has not yet met $W$. If no tight set meets $W$, put $C=U$,
so $W\subseteq C$.
Otherwise let $C$ be the intersection of all tight sets meeting $W$.
By the induction hypothesis, every tight set meeting $W$ contains the
last vertex added to $T$ (initially $y$).
Since all these sets contain this vertex, repeated application of the
preceding paragraph shows that their intersection $C$ is tight and meets
$W$. Since $C$ meets $W$ and $T$ does not, $C\setminus V(T)\ne\varnothing$.
If $C$ has a tight subset containing a vertex outside $T$, choose one
such set $S$ so that every proper tight subset of $S$ lies in $V(T)$.
Otherwise put $S=C$.

We first find an arc $uv$ from $S\cap V(T)$ to $S\setminus V(T)$.
Suppose $S$ is tight. Since $S\setminus V(T)$ does not contain $y$ and
$h(S\setminus V(T))\ge h(S)>0$, the hypothesis gives
$d_D^-(S\setminus V(T))\ge f_W(S\setminus V(T))\ge f_W(S)$.
Both ends of every arc of $T$ lie in $V(T)$, so no arc of $T$ enters
$S\setminus V(T)$. Thus in $D-A(T)$ at least $f_W(S)$ arcs enter
$S\setminus V(T)$, whereas exactly $f_W(S)-1$ arcs enter $S$ by tightness.
Hence at least one arc goes from $S\cap V(T)$ to $S\setminus V(T)$.
Take $uv$ to be such an arc. If $S$ is not tight,
then $S=C$ by the choice of $S$. As $C$ is tight whenever a tight set
meets $W$, we have $C=U$. Since $y\in V(T)$ and $W\cap V(T)=\varnothing$,
every $(y,W)$-path in $D\langle U\rangle$ contains an arc from $V(T)$
to $U\setminus V(T)$. Choose such an arc $uv$.

The arc $uv$ enters no tight set. Otherwise it would enter a tight set
$X$ with $v\in S\cap X$ and $u\in S\setminus X$. If $S$ is tight,
then $S\cap X$ is tight since $S$ and $X$ meet at $v$.
If $S$ is not tight, then $S=U$ and $S\cap X=X$.
Thus $S\cap X$ is a proper tight subset of $S$ containing $v\notin V(T)$,
contrary to the choice of $S$. 

We show that after adding $uv$ to $T$, \eqref{treebound} still holds
and every tight set meeting $W$ contains $v$.
Only sets entered by $uv$ lose an entering arc in
$D-A(T)$. Suppose $uv$ enters $X\subseteq U$ and $h(X)>0$.
Since $uv$ enters no tight set, \eqref{treebound} is strict for $X$
before the extension, so at least $f_W(X)$ arcs enter $X$. At least
$f_W(X)-1$ remain. For $h(X)=0$ the bound holds since $f_W(X)-1\le 0$.
Thus \eqref{treebound} holds after the extension. If $X$ was tight and
met $W$ before the extension, then $C\subseteq X$ by the definition of
$C$, so $v\in S\subseteq C\subseteq X$.
If a set $X$ becomes tight on adding $uv$ to $T$, then $uv$ enters $X$,
so $v\in X$.

We now choose a $(y,W)$-path $P$ in $T$ and verify the in-degree bound in $D-A(P)$.
As long as $T$ is disjoint from $W$, we can add a new vertex of $U$ to
$T$. Since $U$ is finite, $T$ must eventually meet $W$. Stop when the
first vertex $z\in W$ is added and take $P$ to be the $(y,z)$-path in $T$. Let
$\varnothing\ne X\subseteq U$. If fewer than $h(X)$ arcs enter $X$ in
$D-A(T)$, then \eqref{treebound} and the definition of $f_W$ imply that
$X$ meets $W$ and exactly $h(X)-1$ arcs enter $X$. Thus $X$ is tight.
By construction, every tight set meeting $W$ contains the last vertex
added to $T$, namely $z$.
Since $A(P)\subseteq A(T)$,
we obtain $d^-_{D-A(P)}(X)\ge d^-_{D-A(T)}(X)\ge h(X)-|X\cap\{z\}|$
for all $\varnothing\ne X\subseteq U$.
\end{proof}

Let $V$ be a vertex set. Let $h$ and $g$ be non-increasing, intersecting
supermodular functions from $\{X:\varnothing\ne X\subseteq V\}$ to $\mathbb Z_{\ge0}$.
For a directed multigraph $G$ on $V$, put
$F_G(X)=d_G^+(X)-g(X)$ for $\varnothing\ne X\subseteq V$.
The next lemma gives a lower bound on $F_G(X)$
for all $\varnothing\ne X\subseteq U$ and on $d_G^-(X)$ whenever
$X\setminus Y\ne\varnothing$.

\begin{lemma}\label{outside}
Let $H$ and $G$ be directed multigraphs on $V$. Fix
$\varnothing\ne Y\subseteq U\subseteq V$, $z\in U$ and
$z'\in Y\cup\{z\}$. Suppose that $d_H^-(X)\ge h(X)-|X\cap\{z\}|$
for all $\varnothing\ne X\subseteq U$. Suppose also that every arc in
$A(H)\setminus A(G)$ has both ends in $Y$ and that
$F_G(S)\ge F_G(Y)$ for all $\varnothing\ne S\subseteq Y$. If $z'\ne z$
and $z\notin Y$, suppose further that $G$ contains a $(Y,z)$-path
arc-disjoint from $H$.
Then the following hold for all $\varnothing\ne X\subseteq U$.
\begin{enumerate}[label=\textup{(\roman*)}]
\item If $X\cap Y=\varnothing$, then $F_G(X)\ge F_H(X)$.
Otherwise $F_G(X)\ge F_H(X\cup Y)$.
\item If $X\setminus Y\ne\varnothing$, then
$d_G^-(X)\ge h(X)-|X\cap\{z'\}|$.
\end{enumerate}
\end{lemma}

\begin{proof}
Let $S\subseteq V$ with $S\cap Y\ne\varnothing$. By submodularity of $d_G^+$,
$d_G^+(S)+d_G^+(Y)\ge d_G^+(S\cap Y)+d_G^+(S\cup Y)$.
Intersecting supermodularity gives $g(S)+g(Y)\le g(S\cap Y)+g(S\cup Y)$.
Subtracting and using $F_G(S\cap Y)\ge F_G(Y)$ gives
\[
 F_G(S)-F_G(S\cup Y)\ge F_G(S\cap Y)-F_G(Y)\ge0.
\]
Since $g(S)\ge g(S\cup Y)$, it follows that $d_G^+(S)\ge d_G^+(S\cup Y)$
as well. If $X\cap Y\ne\varnothing$, the above estimate with $S=X$ gives
$F_G(X)\ge F_G(X\cup Y)$. By assumption, every arc of $H$ leaving
$X\cup Y$ belongs to $G$, so $F_G(X\cup Y)\ge F_H(X\cup Y)$.
If $X\cap Y=\varnothing$, every arc of $H$ leaving $X$ belongs
to $G$, which gives (i).

For (ii), first suppose that $Y\subseteq X$. Then
every arc of $H$ entering $X$ belongs to $G$, so $d_G^-(X)\ge d_H^-(X)$.
Also, $z\in X$ implies $z'\in X$. Hence the in-degree hypothesis gives
$d_H^-(X)\ge h(X)-|X\cap\{z\}|\ge h(X)-|X\cap\{z'\}|$.

Now suppose $Y\setminus X\ne\varnothing$ and let $S=V\setminus X$. Since $S\cap Y\ne\varnothing$, the
out-degree inequality from the first paragraph of the proof gives
$d_G^-(X)=d_G^+(S)\ge d_G^+(S\cup Y)=d_G^-(X\setminus Y)$.
Every arc of $H$ entering $X\setminus Y$ ends outside $Y$ and hence
belongs to $G$. Thus $d_G^-(X\setminus Y)\ge d_H^-(X\setminus Y)$.
Since $X\setminus Y\ne\varnothing$, the in-degree hypothesis in $H$ gives
\[
 d_G^-(X)\ge d_G^-(X\setminus Y)\ge d_H^-(X\setminus Y)
 \ge h(X\setminus Y)-|(X\setminus Y)\cap\{z\}|.
\]
Since $h(X\setminus Y)\ge h(X)$, this estimate gives (ii) whenever
$z\notin X\setminus Y$ or $z'\in X$. It remains to consider $z\in X\setminus Y$ and $z'\notin X$.
Then $z\notin Y$ and $z'\ne z$, so by hypothesis $G$ contains a
$(Y,z)$-path arc-disjoint from $H$. Since the path starts in $Y$ and ends
in $X\setminus Y$, it contains an arc entering $X\setminus Y$ that does not belong to $H$.
Hence $d_G^-(X)\ge d_G^-(X\setminus Y)\ge d_H^-(X\setminus Y)+1$.
Since $z\in X\setminus Y$, the in-degree hypothesis gives
$d_H^-(X\setminus Y)\ge h(X\setminus Y)-1$. Thus
$d_G^-(X)\ge h(X\setminus Y)\ge h(X)$, as required.
\end{proof}

We now choose a path satisfying the in-degree bound of
Lemma~\ref{initial} so that deleting its arcs also preserves the
required out-degree bound.

\begin{lemma}\label{variable}
Let $D$ be a directed multigraph. Fix $y\in U\subseteq V(D)$ and
$\varnothing\ne W\subseteq U$. Suppose that
$d_D^-(X)\ge f_W(X)-|X\cap\{y\}|$ for all $\varnothing\ne X\subseteq U$
with $h(X)>0$. Suppose also that $F_D(X)\ge F_D(U)$ for all
$\varnothing\ne X\subseteq U$, with strict inequality if $X\cap W=\varnothing$.
Then $D\langle U\rangle$ contains a $(y,W)$-path $P$ with terminal
vertex $z$ such that $H=D-A(P)$ satisfies the following for all
$\varnothing\ne X\subseteq U$.
\begin{enumerate}[label=\textup{(\roman*)}]
\item $d_H^-(X)\ge h(X)-|X\cap\{z\}|$.
\item $F_H(X)\ge F_D(U)$.
\end{enumerate}
\end{lemma}

\begin{proof}
We proceed by induction on $|U|$. If $y\in W$, take the trivial path at $y$.
Then $z=y$ and $H=D$. For $h(X)>0$, (i) follows from the in-degree
hypothesis since $f_W(X)\ge h(X)$, and for $h(X)=0$ it follows from
$d_D^-(X)\ge0$. Condition (ii) is the hypothesis $F_D(X)\ge F_D(U)$. 

We may therefore assume that $y\notin W$. For all $\varnothing\ne S\subseteq U\setminus W$, the hypothesis gives $F_D(S)>F_D(U)$ since $S\cap W=\varnothing$. Also, $g(S)\ge g(U)$ since $g$ is non-increasing.
Hence $d_D^+(S)>d_D^+(U)$, so some arc goes from $S$ to $U\setminus S$.
Start with the out-tree consisting of $y$ alone. At each step, let $S$
be the vertex set of the current out-tree. If $S\cap W=\varnothing$,
extend the tree by an arc from $S$ to $U\setminus S$. Each
step adds a new vertex, so the tree eventually contains a vertex of $W$.
The resulting out-tree contains a $(y,W)$-path. By
Lemma~\ref{initial}, we may choose such a path satisfying (i). 

Write the sets $\varnothing\ne X\subseteq U$ as $X_1,\ldots,X_r$ so that
those disjoint from $W$ precede those intersecting $W$. If $X_i$ and $X_k$
both intersect $W$ or are both disjoint from $W$, require $|X_i|\ge |X_k|$
for $i<k$. Put
\[
 \beta:=\max_P\min_{i\in[r]}F_{D-A(P)}(X_i),
\]
where $P$ ranges over the $(y,W)$-paths in $D\langle U\rangle$ satisfying (i).
For each path $P$ attaining the maximum, let $j$ be the least index
with $F_{D-A(P)}(X_j)=\beta$. Choose $P^*$ with $j$ as large as possible
and denote the corresponding index by $j^*$.
With $H^*=D-A(P^*)$, we have $F_{H^*}(X_{j^*})=\beta$ and
$F_{H^*}(X_i)>\beta$ for all $i<j^*$.

Suppose that $P^*$ does not satisfy (ii). Then $F_{H^*}(X)<F_D(U)$
for some $\varnothing\ne X\subseteq U$, so
$F_{H^*}(X_{j^*})=\beta\le F_{H^*}(X)<F_D(U)$.
Since $P^*$ lies in $D\langle U\rangle$, no arc of $P^*$ leaves $U$.
Hence $F_{H^*}(U)=F_D(U)$, so $X_{j^*}\subsetneq U$.
Applying the hypothesis on $F_D$ to $X_{j^*}$ gives
$F_D(X_{j^*})\ge F_D(U)>F_{H^*}(X_{j^*})$. The difference
$F_D(X_{j^*})-F_{H^*}(X_{j^*})$ counts the arcs of $P^*$ leaving
$X_{j^*}$, so at least one such arc exists. Let $a$ and $z$ be the first vertex of $X_{j^*}$ on $P^*$
and the terminal vertex of $P^*$, respectively. We next construct another
$(y,W)$-path with the same initial segment $P^*[y,a]$.
See Figure~\ref{fig:auxiliary-path} for an illustration.

\begin{figure}[H]
\centering
\scalebox{0.9}{%
\begin{tikzpicture}[x=1cm,y=1cm,font=\small,
 arc/.style={line width=.69pt,-{Stealth[length=1.85mm,width=1.38mm]},shorten >=1.5pt},
 set/.style={line width=.43pt,black!68},tset/.style={densely dotted,line width=.63pt},
 pt/.style={circle,fill=black,inner sep=0pt,minimum size=3.9pt}]
\newcommand{\setX}{\draw[set] (3.3,0) ellipse (2.46 and 1.18);
 \node at (2.65,-.82) {$X_{j^*}$};}
\newcommand{\vertex}[3]{\node[pt] at (#1) {};\node[#2=2.1pt,inner sep=1pt] at (#1) {$#3$};}
\newcommand{\Tleft}{\draw[tset] (4.45,-.06) ellipse (.72 and .43);
\node at (4.5,-.68) {$T$};}
\newcommand{\rightW}{(5.99,-.70) ellipse (1.61 and .52)}
\newcommand{\Lcoords}{\coordinate(y) at (.02,-.48);\coordinate(a) at (1.35,-.21);
\coordinate(c) at (1.87,.29);\coordinate(b) at (2.63,.50);
\coordinate(u) at (3.51,1.7);\coordinate(t) at (4.02,.00);
\coordinate(s) at (4.85,-.12);\coordinate(z) at (6.39,-.72);}
\newcommand{\Lcore}{\draw[arc](a)--(c);\draw[arc](c)--(b);
\vertex{a}{below}{a}\vertex{b}{above left}{b}\node[pt] at (c) {};}
\newcommand{\Rcoords}{\coordinate(y) at (.02,-.48);\coordinate(a) at (1.38,-.22);
\coordinate(x) at (2.29,.32);\coordinate(o) at (3.17,1.70);
\coordinate(k) at (3.90,.32);\coordinate(b) at (4.94,.05);
\coordinate(u) at (5.94,.93);\coordinate(z) at (6.87,-.62);}
\newcommand{\Rcore}{\draw[arc](a)--(x);\draw[arc](k)--(b);\draw[arc](b)--(u);\draw[arc](u)--(z);
\vertex{a}{below}{a}\vertex{x}{below}{x}\vertex{k}{below}{x'}\vertex{b}{yshift=2mm,above left}{b}
\vertex{u}{above}{u}\vertex{z}{below}{z}}
\node at (-.86,.17) {$P^*$};\node at (-.86,-3.22) {$R$};
\begin{scope}
\Lcoords\setX\Tleft
\draw[set] (6.39,-.72) ellipse (.60 and .50);
\node at (6.62,-.49) {$W$};
\draw[arc](y)--(a);\draw[arc](b) to[out=52,in=172] (u);
\draw[arc](u) to[out=-2,in=82] (t);\draw[arc](t)--(s);\draw[arc](s)--(z);
\Lcore\vertex{y}{above}{y}\vertex{u}{above}{u}\vertex{z}{below}{z}
\node[pt] at (s) {};\node[pt] at (t) {};
\end{scope}
\begin{scope}[xshift=7.7cm]
\Rcoords
\begin{scope}
\clip (3.3,0) ellipse (2.46 and 1.18);
\fill[black!16] \rightW;
\end{scope}
\setX\draw[set] \rightW;
\node[pt] at (4.82,-.64) {};\node at (5.12,-.60) {$T$};
\node at (6.13,-.87) {$W$};
\draw[arc](y)--(a);\draw[arc](x) to[out=77,in=180](o);
\draw[arc](o) to[out=0,in=105](k);\node[pt] at (o) {};\Rcore\vertex{y}{above}{y}
\end{scope}
\begin{scope}[yshift=-3.35cm]
\Lcoords\setX\Lcore

\end{scope}
\begin{scope}[xshift=7.7cm,yshift=-3.35cm]
\Rcoords\setX
\draw[arc,densely dashed] (x) to[bend left=14] (k);\Rcore

\end{scope}
\node at (3.28,-4.98) {(a)\quad $X_{j^*}\cap W=\varnothing$};
\node at (10.95,-4.98) {(b)\quad $X_{j^*}\cap W\ne\varnothing$};
\end{tikzpicture}}
\caption{Construction of $R$ from $P^*$. In (a), $R=P^*[a,b]$ and
$T=X_{j^*}\cap V(P^*[u,z])$. In (b), $T=X_{j^*}\cap W$ and the
arc $xx'$ replaces the subpath $P^*[x,x']$.}
\label{fig:auxiliary-path}
\end{figure}
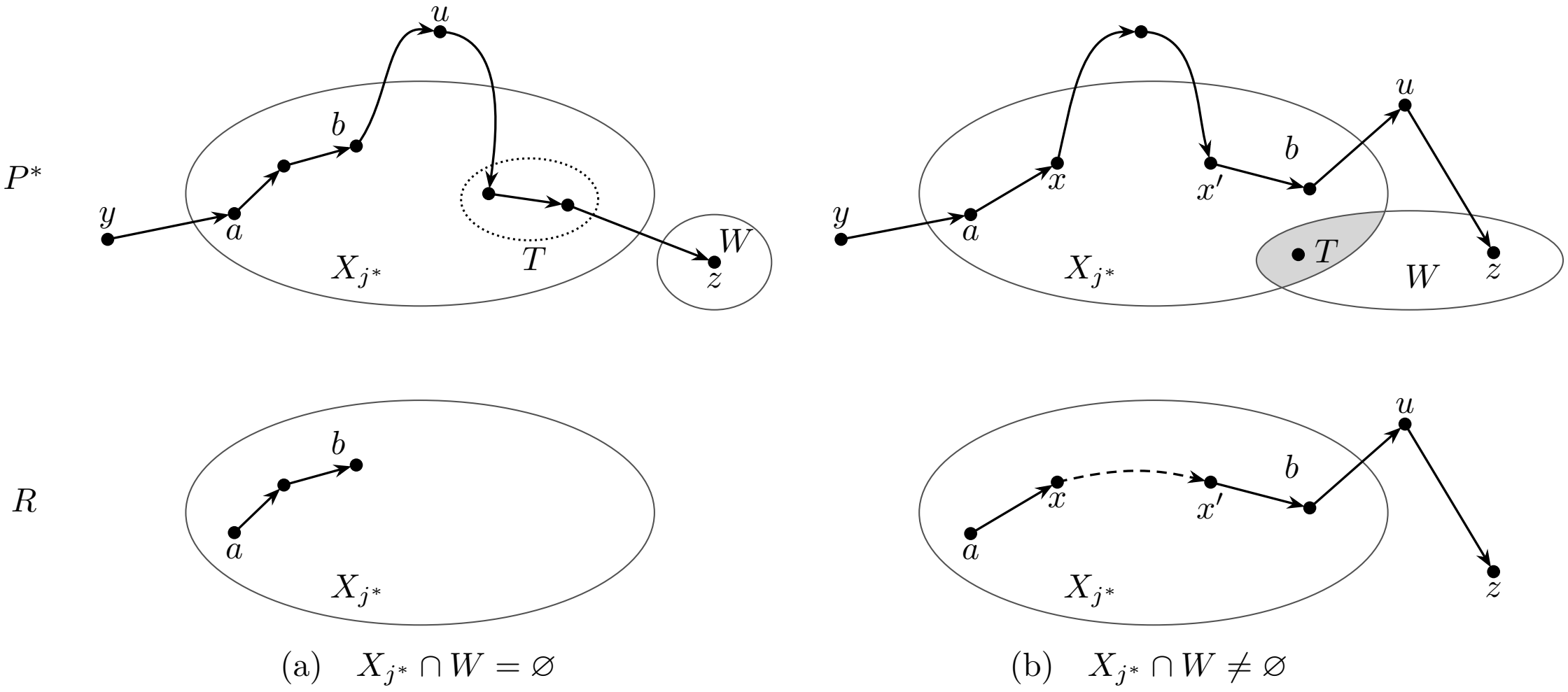

Suppose first that $X_{j^*}\cap W=\varnothing$. The hypothesis gives 
$F_D(X_{j^*})>F_D(U)>\beta=F_{H^*}(X_{j^*})$.
Thus at least two arcs of $P^*$ leave $X_{j^*}$.
Let $bu$ be the first such arc, and put $R=P^*[a,b]$ and
$T=X_{j^*}\cap V(P^*[u,z])$. Then $T\ne\varnothing$, since $P^*$ returns
to $X_{j^*}$ before leaving it a second time. No arc of $R$ leaves $X_{j^*}$. 
Now suppose $X_{j^*}\cap W\ne\varnothing$. Put $T=X_{j^*}\cap W$, and let
$bu$ be the last arc of $P^*$ leaving $X_{j^*}$. To obtain $R$ from $P^*[a,z]$, replace $P^*[x,x']$
by a new arc $xx'$ whenever $P^*[a,b]$ leaves $X_{j^*}$ at $x$ and
next enters it at $x'$. Thus $R[a,b]$ lies in $X_{j^*}$ and
$R[b,z]=P^*[b,z]$, so $bu$ is the only arc of $R$ leaving $X_{j^*}$.

Put $B=H^*\cup R$. Since $R$ is arc-disjoint from $H^*$ and
$F_{H^*}(X_{j^*})=\beta$, we have $F_B(X_{j^*})=\beta+d_R^+(X_{j^*})$.
Thus $F_B(X_{j^*})=\beta$ if $X_{j^*}\cap W=\varnothing$ and
$F_B(X_{j^*})=\beta+1$ if $X_{j^*}\cap W\ne\varnothing$.
Moreover, $X_{j^*}\cap W\subseteq T$, and every vertex of $P^*$ in
$X_{j^*}$ lies on $R$ or belongs to $T$.
To apply induction on $X_{j^*}$, we verify the two cut conditions in $B$.

\begin{claim}
Let $\varnothing\ne S\subseteq X_{j^*}$. If $h(S)>0$, then
$d_B^-(S)\ge f_T(S)-|S\cap\{a\}|$. Moreover, $F_B(S)\ge F_B(X_{j^*})$,
with strict inequality if $S\cap T=\varnothing$.
\end{claim}

\begin{proof}
For the in-degree bound, observe that $z\in S$ implies $z\in T$,
since $X_{j^*}\cap W\subseteq T$. Thus (i) gives
$d_{H^*}^-(S)\ge f_T(S)-1$. If $a\in S$, then
$d_B^-(S)\ge d_{H^*}^-(S)\ge f_T(S)-1=f_T(S)-|S\cap\{a\}|$.
If $a\notin S$ and $R$ contains a vertex of $S$, then $R$ enters $S$
since it starts at $a$. Hence $d_B^-(S)\ge f_T(S)$. Now suppose
$S\cap V(R)=\varnothing$. Then $z\notin S$, since $R$ contains $z$
whenever $z\in X_{j^*}$. By (i), $d_B^-(S)\ge d_{H^*}^-(S)\ge h(S)$.
This gives the bound if $S\cap T\ne\varnothing$. If $S\cap T=\varnothing$,
then $S$ contains no vertex of $P^*$ or $W$. In particular $y\notin S$,
so the hypothesis gives $d_B^-(S)=d_D^-(S)\ge h(S)+1=f_T(S)$.

For the out-degree bound, first suppose $X_{j^*}\cap W=\varnothing$.
Then $F_B(S)\ge F_{H^*}(S)\ge\beta=F_B(X_{j^*})$. If $S\cap T=\varnothing$,
then $P^*[u,z]$ avoids $S$. Only $a$ lies in both $P^*[y,a]$ and
$X_{j^*}$, and $B$ contains $P^*[a,b]$. Thus every arc of $D$ leaving
$S$ belongs to $B$, except possibly $bu$. Since $S\cap W=\varnothing$,
we have $F_B(S)\ge F_D(S)-1\ge F_D(U)>\beta$.

Now suppose $X_{j^*}\cap W\ne\varnothing$. If $P^*[a,b]$ contains a
vertex of $S$, then $R$ contains that vertex and continues to
$u\notin X_{j^*}$. Hence an arc of $R$ leaves $S$, giving
$F_B(S)\ge F_{H^*}(S)+1\ge\beta+1$. Otherwise every arc of $P^*$
leaving $S$ lies on $P^*[b,z]$, which is contained in $R$. Hence
$F_B(S)\ge F_D(S)\ge F_D(U)\ge\beta+1$. In both cases
$F_B(S)\ge F_B(X_{j^*})$. If $S\cap T=\varnothing$, then $S\cap W=\varnothing$.
Thus $F_D(S)>F_D(U)$ by hypothesis. Also $S$ precedes $X_{j^*}$ in the
ordering since $X_{j^*}\cap W\ne\varnothing$, so $F_{H^*}(S)>\beta$.
The two estimates now give $F_B(S)>\beta+1$.
\end{proof}

Since $X_{j^*}\subsetneq U$, the claim allows us to apply induction to
$B$ with $X_{j^*},a,T$ in place of $U,y,W$. We obtain an
$(a,T)$-path $Q$ in $B\langle X_{j^*}\rangle$ with terminal vertex $t$.
If $X_{j^*}\cap W=\varnothing$, then $a$ precedes $u$ on $P^*$ and
$T\subseteq V(P^*[u,z])$, so $a\notin T$. Otherwise $T\subseteq W$
and $a$ precedes $z$, the only vertex of $W$ on $P^*$. Thus in either
case $a\notin T$, and $V(Q)\cap T=\{t\}$.
For $G=B-A(Q)$ we have
\begin{equation}\label{localgoal}
 d_G^-(S)\ge h(S)-|S\cap\{t\}| \mbox{ and } F_G(S)\ge F_B(X_{j^*})
 \mbox{ for } \varnothing\ne S\subseteq X_{j^*}.
\end{equation}
Follow $P^*[y,a]$ and then $Q$, replacing each new arc $xx'$ on $Q$
by $P^*[x,x']$. These subpaths of $P^*[a,b]$ have pairwise disjoint
sets of internal vertices, all outside $X_{j^*}$. Since $a$ is the
first vertex of $X_{j^*}$ on $P^*$, this gives a $(y,t)$-path.
If $X_{j^*}\cap W=\varnothing$, continue along $P^*[t,z]$. Otherwise
stop at $t$. Denote the resulting path by $P'$, its terminal vertex by
$z'$, and put $H'=D-A(P')$.

If $X_{j^*}\cap W=\varnothing$, then $P^*[t,z]$ is disjoint from
$P^*[y,a]$. Every vertex of $P^*[t,z]$ in $X_{j^*}$ belongs to $T$,
and $Q$ meets $T$ only at $t$. Thus $P'$ is a $(y,W)$-path with
$z'=z$. Adding $P^*[b,t]$ to $G$ gives $H'$, and no arc of this
subpath belongs to $G$. For $t\in X\subseteq X_{j^*}$, an arc of
$P^*[u,t]$ enters $X$ since $u\notin X_{j^*}$. Hence \eqref{localgoal}
gives $d_{H'}^-(X)\ge d_G^-(X)+|X\cap\{t\}|\ge h(X)$ for all
$\varnothing\ne X\subseteq X_{j^*}$. Also $F_{H'}(X)\ge F_G(X)\ge\beta$.
The arc $bu$ leaves $X_{j^*}$, so $F_{H'}(X_{j^*})>\beta$.
Every $X_i\subsetneq X_{j^*}$ is disjoint from $W$ and has fewer
vertices than $X_{j^*}$, so $i>j^*$.

If $X_{j^*}\cap W\ne\varnothing$, then $z'=t$. Since $P^*[y,b]$
avoids $W$ and $Q$ meets $T=X_{j^*}\cap W$ only at $t$, the only
vertex of $W$ on $P'$ is $t$. To obtain $H'$ from $G$, replace each
remaining new arc $xx'$ by $P^*[x,x']$. These subpaths are pairwise
arc-disjoint and use no arc of $G$. If $xx'$ enters or leaves a set
$X$, then so does an arc of $P^*[x,x']$. Thus \eqref{localgoal}
gives $d_{H'}^-(X)\ge h(X)-|X\cap\{z'\}|$ and
$F_{H'}(X)\ge F_B(X_{j^*})=\beta+1$ for $\varnothing\ne X\subseteq X_{j^*}$.

It remains to consider $X_i\not\subseteq X_{j^*}$. In either construction
$d_{H'}^-(X_i)\ge d_G^-(X_i)$ and $F_{H'}(X_i)\ge F_G(X_i)$.
We apply Lemma~\ref{outside} to $H^*$ and $G$. Since $Q$ lies in
$X_{j^*}$, every arc of $H^*$ with an end outside $X_{j^*}$ belongs
to $G$, and $F_G(X_{j^*})=F_B(X_{j^*})$. By \eqref{localgoal},
$F_G(S)\ge F_G(X_{j^*})$ for $\varnothing\ne S\subseteq X_{j^*}$.
If $z'\ne z$ and $z\notin X_{j^*}$, then $R$ ends at $z$. From its last
vertex in $X_{j^*}$, follow $R$ to $z$. This gives an $(X_{j^*},z)$-path
in $G$ arc-disjoint from $H^*$ since the subpath uses no arc of $Q$ or $H^*$.

Lemma~\ref{outside}(ii) gives $d_{H'}^-(X_i)\ge h(X_i)-|X_i\cap\{z'\}|$.
By Lemma~\ref{outside}(i), $F_{H'}(X_i)\ge F_{H^*}(X_i)$ if
$X_i\cap X_{j^*}=\varnothing$, and $F_{H'}(X_i)\ge F_{H^*}(X_i\cup X_{j^*})$
otherwise. Both bounds are at least $\beta$. Suppose $i<j^*$.
Then $F_{H^*}(X_i)>\beta$. Also $X_i\cup X_{j^*}$ has more vertices
than $X_{j^*}$. If $X_{j^*}$ intersects $W$, so does the union.
If $X_{j^*}$ is disjoint from $W$, then $X_i$ is also disjoint from $W$
since $i<j^*$. Thus the union precedes $X_{j^*}$ in the ordering, giving
$F_{H^*}(X_i\cup X_{j^*})>\beta$.

Hence $P'$ satisfies (i), $F_{H'}(X_i)\ge\beta$ for all $i\in[r]$,
and $F_{H'}(X_i)>\beta$ for all $i\le j^*$. By the choice of $\beta$,
the minimum for $P'$ is $\beta$. The first index attaining this minimum
is greater than $j^*$, contrary to the choice of $P^*$. Thus $P^*$ satisfies (ii).
\end{proof}

We now apply Lemma~\ref{variable} to prove Lemma~\ref{sets}.

\begin{proof}[\bf{Proof of Lemma~\ref{sets}}]
Write $(R,W)$ for a root set and its auxiliary set. We first make
$R=W$ for every pair. We then enlarge each root set to $V(D)$.
At each step we delete the arcs of a path $P$ and replace $(R,W)$ by
$(R',R')$, where $R'=R\cup V(P)$ contains $W$. Let $h(X)$ and $g(X)$
be the sums $a(X)+c(X)$ and $b(X)+c(X)$, respectively, with the
contributions of $(R,W)$ omitted. Both functions count sets disjoint
from $X$, with multiplicity, so both are non-increasing and intersecting
supermodular. Also $g(V(D))=0$. If $X$ intersects $R'$, its new bounds
are $h(X)$ and $g(X)$. If $X\cap R'=\varnothing$, its bounds are
unchanged and no arc of $P$ enters or leaves $X$.

Suppose $R\ne W$. Both sets are singletons. By reversing all arcs if
necessary, we may assume that $R=\{y\}$ is an out-forest root set.
Write $W=\{z\}$. By \eqref{forestcuts}, at least $h(X)+1-|X\cap\{y\}|$
arcs enter $X$ and at least $g(X)$ leave $X$. If $z\notin X$, at least one more arc enters $X$ and one more leaves it since $W$ contributes one to $c(X)$.
Apply Lemma~\ref{variable} with $U=V(D)$ and $h+1$ in place of $h$.
It gives a $(y,z)$-path $P$ such that deleting its arcs leaves at least
$h(X)+1-|X\cap\{z\}|\ge h(X)$ arcs entering $X$ and at least $g(X)$
leaving $X$. Thus \eqref{forestcuts} holds for the new pairs.
Repeat until each root set equals its auxiliary set.

Now $c=a+b$. While a proper root set remains, we keep the out-degree bound in \eqref{forestcuts} and
allow one fewer arc to enter a set containing a vertex $y$.
If both bounds hold, choose any proper root set $R$ and any $y\notin R$.
Otherwise choose a largest set $Z$ violating the in-degree bound.
Every set $X$ violating this bound contains $y$ and satisfies
$2a(X)+b(X)-d_D^-(X)=1$. The function $2a+b-d_D^-$ is intersecting
supermodular and is at most one on nonempty sets. Since $y\in X\cap Z$
and the function equals one on both $X$ and $Z$, it also equals one on
$X\cap Z$ and $X\cup Z$. Thus $X\cup Z$ violates the bound.
By the choice of $Z$, we have $X\subseteq Z$. As $2a(Z)+b(Z)>0$,
some root set $R$ is disjoint from $Z$. Thus $y\notin R$ and every
set violating the in-degree bound is disjoint from $R$.

Reverse all arcs if necessary so that $R$ is an in-forest root set.
Reversal interchanges $a$ and $b$, and hence $h$ and $g$, while $c$
stays the same. In the current orientation \eqref{forestcuts} requires
$f_R(X)$ arcs to enter $X$ and $g(X)$ arcs to leave $X$, with two
more leaving $X$ if $X\cap R=\varnothing$. Only sets containing $y$
and disjoint from $R$ can fall short of either bound, and then by at
most one. Hence $d_D^-(X)\ge f_R(X)-|X\cap\{y\}|$ and
$d_D^+(X)\ge g(X)$. If $X\cap R=\varnothing$, at least
$g(X)+2-1=g(X)+1$ arcs leave $X$. Lemma~\ref{variable} gives
a $(y,R)$-path $P$ with terminal vertex $z$ such that in $D-A(P)$ at
least $h(X)-|X\cap\{z\}|$ arcs enter $X$ and at least $g(X)$ leave $X$.
These are the new bounds for sets intersecting $R'$, allowing one fewer
arc to enter a set containing $z$. Sets disjoint from $R'$ contain
neither $y$ nor a vertex of $P$, so both full bounds still hold for them.
Repeat with $z$ in place of $y$. Each step enlarges $R$ since $y\notin R$.

When all root sets equal $V(D)$, take each forest to have vertex set
$V(D)$ and no arcs. Add the paths back in reverse order, starting with
the last path deleted. Consider the step in which we deleted $A(P)$ and
enlarged $R$ to $R'$. Each vertex of $P$ is now the root of a distinct
component of the forest rooted at $R'$. Add the arcs of $P$ to this
forest. If $R\ne W$, then $R'=V(P)$, so $P$ joins all the components.
Each vertex of $P$ except $y$ gains one entering arc. Hence the forest
is now an out-branching rooted at $y$. If $R=W$, then $z$ is the only
vertex of $P$ in $R$. Each vertex of $P$ except $z$ gains one leaving
arc, so $P$ joins its components into an in-tree rooted at $z$. The
components rooted at vertices of $R\setminus\{z\}$ keep their roots.
Thus the in-forest is again rooted at $R$.

Since $A(P)$ was deleted at this step, none of its arcs belongs to any
of the forests constructed in $D-A(P)$. The forests therefore remain
arc-disjoint when we add $P$. If we reversed all arcs before deleting
$A(P)$, reverse them again after adding $P$. Repeating this for each
deleted path gives the forests with the prescribed root sets.
\end{proof}

For $p=q=1$, we can adapt the proof of Lemma~\ref{sets} to find the
two branchings in polynomial time.

\begin{theorem}\label{thm:algorithm}
Let $D$ be a digraph with $n$ vertices and $m$ arcs, and let $u,v\in V(D)$.
Suppose $d_D^-(X)\ge3$ for all $\varnothing\ne X\subseteq V(D)\setminus\{u\}$
and $d_D^+(X)\ge3$ for all $\varnothing\ne X\subseteq V(D)\setminus\{v\}$.
There is an $O(n^3(n+m))$-time algorithm that finds arc-disjoint
branchings $B_u^+$ and $B_v^-$ in $D$.
\end{theorem}

\begin{proof}
Let $O$ and $I$ be the root sets of the out-forest and the in-forest,
respectively. Start with $G=D$, $O=\{u\}$, $I=\{v\}$ and $y=v$.
Throughout the construction we maintain the following bounds for
$\varnothing\ne X\subseteq V(G)$.
\[
 d_G^-(X)\ge2\ \text{if }X\cap O=\varnothing,\qquad
 d_G^+(X)\ge2-|X\cap\{y\}|\ \text{if }X\cap I=\varnothing.
\]
Both bounds hold initially by hypothesis. If $X\cap(O\cup I)=\varnothing$,
then $X$ contains neither prescribed root nor any vertex of a deleted path.
Hence at least three arcs enter $X$ and at least three leave $X$ in $G$.

Suppose $O\ne V(G)$ and $I\ne V(G)$. If $y\in I$, then at least two arcs
leave each $\varnothing\ne X\subseteq V(G)\setminus I$, so we may choose
any new $y$ outside $I$. Since $d_G^+(X)\ge1$ for all $\varnothing\ne X\subseteq V(G)\setminus I$, $G$ contains a $(y,I)$-path. In Lemma~\ref{initial},
take $U=V(G)$, $W=I$ and $h(X)=2$ if $X\cap O=\varnothing$, and put
$h(X)=0$ otherwise. The in-degree hypothesis follows since at least two
arcs enter $X$ when $X\cap O=\varnothing$ and at least three enter $X$
when $X\cap(O\cup I)=\varnothing$. The lemma gives a $(y,I)$-path $P$
with terminal vertex $z$ such that in $G-A(P)$ at least $2-|X\cap\{z\}|$
arcs enter each $\varnothing\ne X\subseteq V(G)\setminus O$. If
$\varnothing\ne X\subseteq V(G)\setminus(I\cup V(P))$, then $y\notin X$
and no arc of $P$ leaves $X$, so at least two arcs still leave $X$.
Reverse all arcs of $G-A(P)$ and repeat with $I\cup V(P)$ as the
out-forest root set, $O$ as the in-forest root set and $z$ in place of
$y$. When one root set equals $V(G)$, take its forest to be edgeless.
A search from the other roots gives the remaining forest, with all arcs
reversed for an in-forest. Restore the paths in reverse order as in the
proof of Lemma~\ref{sets} to obtain the two branchings.

To find $P$, grow an out-tree $T$ from $y$ as in Lemma~\ref{initial}.
Take all cuts in $G-A(T)$. By \eqref{treebound}, the tight sets are those
disjoint from $O$ with in-degree one that intersect $I$, and those
disjoint from $O\cup I$ with in-degree two. Every tight set intersecting $I$ contains the last vertex $x$
added to $T$. If $x\notin O$ and the minimum cut from $O$ to $x$ has
value one, let $C$ be the intersection of all sets $X$ with $x\in X$,
$X\cap O=\varnothing$ and $d^-_{G-A(T)}(X)=1$. These are exactly the
tight sets intersecting $I$. If there are none, put $C=V(G)$.

By the proof of Lemma~\ref{initial}, some arc $ab$ from $C\cap V(T)$
to $C\setminus V(T)$ enters no tight set, and any such arc extends $T$.
Both ends belong to every tight set intersecting $I$. We need only
check the tight sets disjoint from $O\cup I$ that contain $b$. If
$b\in O\cup I$, there are none. Otherwise the minimum cut from
$O\cup I$ to $b$ has value at least two by \eqref{treebound}. If its
value exceeds two, there are again no such sets. If its value is two,
we may use $ab$ exactly when $a$ belongs to every set $X$ containing
$b$, disjoint from $O\cup I$ and with $d^-_{G-A(T)}(X)=2$. One cut
computation therefore suffices for all arcs from $C\cap V(T)$ to $b$.

Contract the source set to one vertex and give each arc capacity one.
Use the augmenting path algorithm~\cite{BG}, stopping at flow value
two from $O$ to $x$ or three from $O\cup I$ to $b$. If no augmenting
path remains at a smaller value, the flow is maximum. We then reverse the
residual arcs and search from the sink to find the vertices lying on
the same side as the sink in every minimum cut. Each cut computation
takes $O(n+m)$ time since at most three searches for an augmenting
path are needed. One extension of $T$ requires at most one cut
computation for $C$ and one for each $b$, hence $O(n(n+m))$ time.
Each path requires at most $n-1$ extensions and increases $|O|+|I|$
by at least one. Thus at most $2n-2$ paths are needed, giving a total
running time of $O(n^3(n+m))$.
\end{proof}

\section{Branchings in directed multigraphs with small cuts}\label{subpart}

Throughout this section, $D$ denotes a directed multigraph unless otherwise stated.
For each $\varnothing\ne X\subsetneq V(D)$, put
$\lambda_D(X)=\min\{d_D^-(X),d_D^+(X)\}$ and write $\lambda(X)$
when $D$ is clear. For a multiset $M$ of vertices of $D$ and
$X\subseteq V(D)$, let $m(X)$ count the members of $M$ in $X$,
with multiplicity.

Theorem~\ref{main} requires $\lambda(X)\ge p+q+\max\{p,q\}$ for
every $\varnothing\ne X\subsetneq V(D)$. We shall show that it
suffices to choose a multiset $M$ of $p+q$ vertices of $D$ such that
$\lambda(X)+m(X)\ge p+q+\max\{p,q\}$ for every such $X$. The
following lemma determines when such a multiset exists.

\begin{lemma}\label{cover}
Let $s,t$ be positive integers. There is a multiset $M$ of $s$
vertices of $D$ such that $m(X)\ge t-\lambda(X)$ for every $\varnothing\ne X\subsetneq V(D)$ if and only if
\[
 \sum_{X\in\mathcal X}\bigl(t-\lambda(X)\bigr)\le s
\]
for every family $\mathcal X$ of pairwise disjoint sets $\varnothing\ne X\subsetneq V(D)$.
\end{lemma}

\begin{proof}
If $M$ exists, then $\sum_{X\in\mathcal X}(t-\lambda(X))
\le\sum_{X\in\mathcal X}m(X)=m\bigl(\bigcup_{X\in\mathcal X}X\bigr)
\le m(V(D))=s$, where the first equality holds since the sets in
$\mathcal X$ are pairwise disjoint.

Conversely, suppose that $\sum_{X\in\mathcal X}(t-\lambda(X))\le s$
for every such family $\mathcal X$. Choose a smallest multiset $M$
with $m(X)+\lambda(X)\ge t$ for every $\varnothing\ne X\subsetneq V(D)$.
Such a choice is possible since $t$ copies of each vertex suffice.
We need only show that $|M|\le s$, as we may then add $s-|M|$
copies of any vertex.

By the minimality of $M$, each $v\in M$ lies in a set $X$ with
$m(X)+\lambda(X)=t$. 
Indeed, if $m(X)+\lambda(X)\ge t+1$ whenever
$v\in X\subsetneq V(D)$, we could delete one copy of $v$. 
Observe that deleting one copy of $v$ from $M$
leaves $D$ unchanged and hence does not affect $\lambda(X)$. 
For each $v\in M$, choose one such set $X$ containing $v$.
Let $\mathcal F$ be the family of distinct sets so obtained. We make these choices so that
$\sum_{X\in\mathcal F}|X|$ is minimum. We claim that the
members of $\mathcal F$ are pairwise disjoint. This will give
$|M|=\sum_{X\in\mathcal F}m(X)=\sum_{X\in\mathcal F}(t-\lambda(X))\le s$.

Suppose to the contrary that $X\cap Y\ne\varnothing$ for some distinct $X,Y\in\mathcal F$. Neither contains
the other, as we could then omit the smaller set. Since $X\setminus Y\ne\varnothing$,
we have $m(X\setminus Y)+\lambda(X\setminus Y)\ge t$ by the choice of $M$.
If equality held, we could replace $X$ by $X\setminus Y$ in $\mathcal F$,
since every vertex of $M$ in $X\cap Y$ already belongs to $Y$.
As $|X\setminus Y|<|X|$, this would decrease $\sum_{Z\in\mathcal F}|Z|$,
contrary to the choice of $\mathcal F$. Thus the inequality is strict.
Since $m(X\setminus Y)\le m(X)$, we obtain
$\lambda(X\setminus Y)>t-m(X\setminus Y)\ge t-m(X)=\lambda(X)$.
Similarly, $\lambda(Y\setminus X)>\lambda(Y)$. Thus $X\cup Y\ne V(D)$,
since otherwise $\lambda(X\setminus Y)=\lambda(Y)$ and
$\lambda(Y\setminus X)=\lambda(X)$.

We now show that $X\cup Y$ can replace $X$ and $Y$. Reversing all
arcs if necessary, assume $\lambda(X)=d_D^-(X)$. By submodularity of $d_D^-$,
for all $A,B\subseteq V(D)$ we have
\[
 d_D^-(A)+d_D^-(B)\ge d_D^-(A\cap B)+d_D^-(A\cup B).
\]
If $\lambda(Y)=d_D^+(Y)$, taking $A=X$ and $B=V(D)\setminus Y$ gives
\[
 \lambda(X)+\lambda(Y)
 \ge d_D^-(X\setminus Y)+d_D^+(Y\setminus X)
 \ge \lambda(X\setminus Y)+\lambda(Y\setminus X),
\]
contrary to the two strict inequalities above. Hence
$\lambda(Y)=d_D^-(Y)$. Applying submodularity to $X$ and $Y$, we obtain
$\lambda(X)+\lambda(Y)\ge\lambda(X\cap Y)+\lambda(X\cup Y)$. 
Since $X,Y\in\mathcal F$, we have $m(X)+\lambda(X)=m(Y)+\lambda(Y)=t$.
Using $m(X)+m(Y)=m(X\cap Y)+m(X\cup Y)$, we therefore obtain
$m(X\cup Y)+\lambda(X\cup Y)\le 2t-(m(X\cap Y)+\lambda(X\cap Y))\le t$.
Since $X\cup Y\ne V(D)$, equality holds by the choice of $M$.
We may therefore replace $X$ and $Y$ by $X\cup Y$, reducing the
sum of the sizes by $|X\cap Y|$, a contradiction.
\end{proof}

We now use Lemma~\ref{cover} to weaken the arc-connectivity hypothesis
of Theorem~\ref{main}.

\begin{theorem}\label{disjoint}
Let $p,q$ be positive integers, let $0\le r\le\min\{p,q\}$ be an integer
and put $\ell=p+q+\max\{p,q\}$. Let $D$ be a directed multigraph such that
\[
 \sum_{X\in\mathcal X}\bigl(\ell-\lambda(X)\bigr)\le p+q+r
\]
for every family $\mathcal X$ of pairwise disjoint sets $\varnothing\ne X\subsetneq V(D)$. Then $D$ contains $p$ out-branchings and $q$
in-branchings, all pairwise arc-disjoint, such that the $i$th
out-branching and the $i$th in-branching have a common root for each
$i\in[r]$. The roots of the remaining branchings may be prescribed
arbitrarily.
\end{theorem}

\begin{proof}
Let $a_i$ for $i\in[p]\setminus[r]$ and $b_j$ for $j\in[q]\setminus[r]$
be the prescribed roots of the out-branchings and in-branchings,
respectively. By Lemma~\ref{cover} with $s=p+q+r$ and $t=\ell$, there
is a multiset $M$ of $s$ vertices of $D$ such that
$\lambda(X)+m(X)\ge\ell$ for every $\varnothing\ne X\subsetneq V(D)$.
Choose $r$ members $z_1,\ldots,z_r$ of $M$ and put $a_i=b_i=z_i$
for $i\in[r]$. Let $x_1,\ldots,x_p$, $y_1,\ldots,y_q$ be the
remaining members of $M$, counted with multiplicity.

To apply Lemma~\ref{sets}, put $O_i=\{a_i\}$, $W_i^+=\{x_i\}$ for
$i\in[p]$ and $I_j=\{b_j\}$, $W_j^-=\{y_j\}$ for $j\in[q]$.
For $X=V(D)$ we have $a(X)=b(X)=c(X)=0$. Now let
$\varnothing\ne X\subsetneq V(D)$. Recall that $c(X)$ counts the
auxiliary sets disjoint from $X$, with multiplicity. Of the $s-m(X)$
members of $M$ outside $X$, the $x_i$ and $y_j$ are counted in $c(X)$,
while each $z_i$ is counted in both $a(X)$ and $b(X)$.
The prescribed roots contribute at most $p-r$ to $a(X)$ and
at most $q-r$ to $b(X)$. Hence
\[
 \max\{a(X),b(X)\}+c(X)
 \le s-m(X)+\max\{p-r,q-r\}=\ell-m(X)\le\lambda(X).
\]
Thus \eqref{forestcuts} holds, and each forest given by Lemma~\ref{sets}
is a branching since it has exactly one root.
\end{proof}

For $p=q=r=k$, the condition becomes
$\sum_{X\in\mathcal X}(3k-\lambda(X))\le3k$ for every family
$\mathcal X$ as in Theorem~\ref{disjoint}. Taking the union of each
pair of branchings with a common root gives $k$ pairwise arc-disjoint
strong spanning subdigraphs, each with $2|V(D)|-2$ arcs.

For example, let $D$ be a $5$-arc-strong directed multigraph of order
at least two. If no seven pairwise disjoint sets $\varnothing\ne X\subsetneq V(D)$ satisfy $\lambda(X)=5$, then $D$ has a strong
arc-decomposition. Since $\lambda(X)\ge5$, every family $\mathcal X$ as in
Theorem~\ref{disjoint} satisfies
\[
 \sum_{X\in\mathcal X}(6-\lambda(X))
 \le |\{X\in\mathcal X:\lambda(X)=5\}|\le6.
\]
Taking $k=2$ gives two arc-disjoint strong spanning subdigraphs,
and we may add all remaining arcs to either of them.

We next use Theorem~\ref{disjoint} to find the required branchings
after deleting up to $k$ arcs.

\begin{corollary}\label{deletion}
Let $k$ be a positive integer and let $D$ be a $3k$-arc-strong
directed multigraph. For every $A\subseteq A(D)$ with $|A|\le k$,
$D-A$ contains $k$ out-branchings and $k$ in-branchings with
arbitrarily prescribed roots, all pairwise arc-disjoint.
The bound on $|A|$ is best possible.
\end{corollary}

\begin{proof}
Let $\mathcal X$ be a family as in Theorem~\ref{disjoint}. For each
$X\in\mathcal X$, at least $3k-\lambda_{D-A}(X)$ arcs of $A$ enter
or leave $X$ since $\lambda_D(X)\ge3k$. By disjointness, each arc enters
at most one member of $\mathcal X$ and leaves at most one. Thus
$\sum_{X\in\mathcal X}(3k-\lambda_{D-A}(X))\le2|A|\le2k$
and Theorem~\ref{disjoint} applies to $D-A$ with $p=q=k$ and $r=0$.

To see that the bound is best possible, take the complete digraph
of order $3k+1$. It is $3k$-arc-strong since each vertex set $X$ with $0<|X|<3k+1$ has out-degree $|X|(3k+1-|X|)\ge3k$. Fix distinct vertices
$u,v$ and delete $k+1$ arcs leaving $u$. Only $2k-1$ arcs now leave
$u$, whereas rooting all out-branchings at $u$ and all in-branchings
at $v$ would give $2k$ arc-disjoint $(u,v)$-paths.
\end{proof}

For fixed integers $k\ge2$ and $C\ge0$, Zhou, Bang-Jensen and
Gao~\cite{ZBG} proved that every sufficiently large $k$-arc-strong
digraph with at most $C$ non-neighbours at each vertex contains
$k$ pairwise arc-disjoint strong spanning subdigraphs. Applying
their result with $2k$ in place of $k$, they also obtained $k$
out-branchings and $k$ in-branchings with prescribed roots, all
pairwise arc-disjoint. We now give minimum semi-degree conditions for
both conclusions in $2k$-arc-strong digraphs of arbitrary order.

\begin{corollary}\label{semidegree}
Let $k$ be a positive integer and let $D$ be a $2k$-arc-strong
digraph of order $n$.
\begin{enumerate}[label=\textup{(\roman*)}]
\item If $\delta^0(D)\ge\max\{3k,\lfloor n/3\rfloor\}$, then $D$
contains $k$ out-branchings and $k$ in-branchings with arbitrarily
prescribed roots, all pairwise arc-disjoint.
\item If $\delta^0(D)\ge\max\{3k,\lfloor n/4\rfloor\}$, then $D$
contains $k$ pairwise arc-disjoint strong spanning subdigraphs.
\end{enumerate}
\end{corollary}

\begin{proof}
Put $d=\delta^0(D)$. First suppose $1\le |X|\le d$. Then each vertex of $X$ has
at most $|X|-1$ in-neighbours in $X$ and hence at least $d-|X|+1$
outside $X$. The same holds for out-neighbours. Thus
$\lambda(X)\ge |X|(d-|X|+1)=d+(|X|-1)(d-|X|)\ge d\ge3k$.

Now let $\mathcal X$ be a family as in Theorem~\ref{disjoint}.
Only sets $X$ with $\lambda(X)<3k$ contribute positively to
$\sum_{X\in\mathcal X}(3k-\lambda(X))$. By the preceding bound, each such set
has at least $d+1$ vertices. Since $D$ is $2k$-arc-strong, each
contributes at most $k$.
In (i), $d+1>n/3$, so there are at most two such sets. Hence the sum is
at most $2k$ and Theorem~\ref{disjoint} applies with $p=q=k$ and $r=0$.
In (ii), $d+1>n/4$, so there are at most three such sets. The sum is
therefore at most $3k$. Applying Theorem~\ref{disjoint} with $p=q=r=k$
and taking the union of each pair of branchings gives (ii).
\end{proof}

\section{Arc-connectivity bounds and open problems}\label{lowersec}

\subsection{Branchings with prescribed roots}

For positive integers $p,q$, let $F(p,q)$ be the least $k$ such that every
$k$-arc-strong digraph has $p$ out-branchings and $q$ in-branchings with
arbitrarily prescribed roots, all pairwise arc-disjoint. The roots need not be distinct.
Theorem~\ref{main} and Proposition~\ref{lower} give
$p+q+1\le F(p,q)\le p+q+\max\{p,q\}$.
The bounds agree when $p=q=1$. We conjecture that the lower bound is always sharp.

\begin{conjecture}\label{sharp}
For all positive integers $p,q$, we have $F(p,q)=p+q+1$.
\end{conjecture}

To prove Conjecture~\ref{sharp}, it suffices to find the required branchings
when the $p+q$ prescribed roots are pairwise distinct. In fact, for any $k$,
if every $k$-arc-strong digraph has the required branchings for every choice
of distinct roots, then every $k$-arc-strong directed multigraph contains
the required branchings for any choice of prescribed roots, even when the
roots are not all distinct.

To see this, let $D$ be a $k$-arc-strong directed multigraph with prescribed
roots. Form $D'$ by replacing each vertex $v$ with a complete digraph $D_v$
of order $m>\max\{k,p+q,|A(D)|\}$ and each arc $uv$ with an arc from $D_u$
to $D_v$. For each arc of $D$ leaving $u$, choose a different vertex of $D_u$
as the tail of its replacement in $D'$. Thus $D'$ has no parallel arcs.
If $v$ is prescribed as a root $s$ times, choose a different
vertex of $D_v$ for each of the $s$ branchings. The prescribed roots in
$D'$ are now pairwise distinct. The digraph $D'$ is $k$-arc-strong since
each $D_v$ is $(m-1)$-arc-strong, $m-1\ge k$, and contracting each $D_v$
to $v$ recovers $D$.

By hypothesis, $D'$ has pairwise arc-disjoint branchings with these roots.
Contract each $D_v$ to $v$ and delete loops. Each arc of $D$ was replaced
by a single arc of $D'$, so the resulting spanning subdigraphs of $D$ are
pairwise arc-disjoint. Let $B$ be an out-branching rooted at $x\in V(D_v)$.
For every $w\ne v$, a path in $B$ from $x$ to a vertex of $D_w$ becomes
a $(v,w)$-walk after contraction. Thus the subdigraph obtained from $B$
contains an out-branching rooted at $v$. The same argument with all arcs
reversed gives the in-branchings at their prescribed roots.

\subsection{Strong spanning subdigraphs}

For $k\ge2$, Conjecture~\ref{sharp} with $p=q=k$ would lower the bound in
Corollary~\ref{strong} from $3k$ to $2k+1$. Whether $2k$-arc-connectivity
suffices for $k$ arc-disjoint strong spanning subdigraphs remains open
for $k\ge2$. The case $k=2$ leads to the following problem.

\begin{problem}
Determine the least integer $K$ such that every $K$-arc-strong digraph
of order at least two has a strong arc-decomposition.
\end{problem}

Corollary~\ref{strong} gives $K\le6$, while Proposition~\ref{lower} with
$p=q=1$ gives $K\ge3$.
The proof of $K\le6$ relied on two in-branchings and two out-branchings,
all rooted at the same vertex $r$ and pairwise arc-disjoint.
For a strong arc-decomposition, it suffices to find two pairs, each
consisting of an in-branching and an out-branching rooted at $r$, such
that no arc belongs to both pairs. This indicates that $K=6$ is
probably not the answer.
We believe that $K\leq 4$ holds, and so far we do not know of any example
ruling out the possibility that $K=3$.

\begin{problem}
Determine the least integer $L$ such that, for every $L$-arc-strong digraph
$D$ and every $u\in V(D)$, there is an out-branching $B_u^+$ rooted at $u$
such that $D-A(B_u^+)$ is strong.
\end{problem}

Proposition~\ref{lower} with $p=q=1$
and Corollary~\ref{nonseparating} give $3\le L\le5$. We also have $L\le K$
since we can choose $B_u^+$ in either part of a strong arc-decomposition. It remains possible that $L=3<K$.

\section*{Declaration of generative AI use}
The proof of the main result grew out of many rounds of discussion
between the authors and ChatGPT. During these exchanges, ChatGPT helped
the authors explore possible proof strategies and assisted in drafting
and revising the manuscript.
The authors carefully reviewed and
revised the manuscript, simplifying proofs and developing more direct
arguments. The authors have verified all mathematical arguments and results
and take full responsibility for the content of the manuscript.

\end{document}